\documentclass[11pt,a4paper]{amsart}
\usepackage[margin=1in]{geometry}
\usepackage{amsmath,amssymb,amsthm,mathtools,booktabs,enumitem}
\usepackage{xcolor}
\usepackage[colorlinks=true,linkcolor=blue!50!black,citecolor=blue!50!black,urlcolor=blue!50!black]{hyperref}

\newtheorem{theorem}{Theorem}[section]
\newtheorem{proposition}[theorem]{Proposition}
\newtheorem{lemma}[theorem]{Lemma}
\newtheorem{corollary}[theorem]{Corollary}
\newtheorem{conjecture}[theorem]{Conjecture}
\theoremstyle{definition}
\newtheorem{definition}[theorem]{Definition}
\newtheorem{example}[theorem]{Example}
\theoremstyle{remark}
\newtheorem{remark}[theorem]{Remark}
\numberwithin{equation}{section}

\newcommand{\Z}{\mathbb{Z}}
\newcommand{\Q}{\mathbb{Q}}
\newcommand{\F}{\mathbb{F}}
\newcommand{\Zi}{\mathbb{Z}[i]}
\newcommand{\Nm}{\mathrm{N}}
\newcommand{\Res}{\operatorname{Res}}
\newcommand{\disc}{\operatorname{disc}}
\newcommand{\lc}{\operatorname{lc}}
\newcommand{\ind}{\operatorname{ind}}
\newcommand{\Cl}{\operatorname{Cl}}
\newcommand{\OK}{\mathcal{O}_K}
\newcommand{\Bad}{B_{\mathrm{ad}}}
\newcommand{\red}[1]{\overline{#1}}
\newcommand{\fp}{\mathfrak{p}}
\newcommand{\fP}{\mathfrak{P}}
\newcommand{\fQ}{\mathfrak{Q}}

\title{Gaussian evaluations, Newton polygons and arithmetic}
\author{Abhipsa Bhattacharjee}
\address{Harish-Chandra Research Institute, Chhatnag Road, Jhunsi, Prayagraj 211019, India}
\date{}

\begin{document}

\begin{abstract}
If $f=gh$ in $\Z[x]$, then $g(i)h(i)=f(i)$ in $\Zi$, so the factors of $f$ are constrained by the divisors of $f(i)$. We turn this observation into three kinds of results: exact finite factor tests in low degree; norm criteria, including a refinement that uses the derivative $f'(i)$; and a bound for the number of irreducible factors coming from a residual polynomial at a Gaussian prime. We then treat polynomials $F=A\Phi^m+p^k$ with $A,\Phi$ monic, $\Phi$ irreducible modulo $p$, $\red A$ coprime to $\red\Phi$, and $\gcd(m,k)=1$. If such an $F$ is reducible, it has a monic factor $C$ with $1\le\deg C\le\deg A$ and $|\Res(C,\Phi)|=1$. For $\Phi=x^2+1$ this gives a finite test, and a complete classification when $A$ is quadratic. For the family $x(x^2+1)^m+p^k$ we prove irreducibility criteria, compute the index $[\OK:\Z[\alpha]]$ exactly when $p\equiv3\pmod 4$ and $\gcd(m,k)=1$, and describe the ideal classes of the primes above $p$.
\end{abstract}

\maketitle

\section{Introduction}

Let $f\in\Z[x]$ and let $\theta$ be an algebraic integer. Every factorization $f=gh$ in $\Z[x]$ yields a factorization $f(\theta)=g(\theta)h(\theta)$ in $\Z[\theta]$. This simple fact leads to two questions.
\begin{enumerate}[label=(\roman*)]
\item Which polynomials of small degree can take the values allowed for a factor $g(\theta)$? Since these values divide $f(\theta)$, there are only finitely many candidates up to units.
\item When does the position of the roots of $f$ rule out every allowed value?
\end{enumerate}
Sections~\ref{sec:eval}--\ref{sec:finite} answer (i). The basic tool is division with remainder by $x^2+1$ (evaluation at $i$) and, where useful, also by $x^2+x+1$ (evaluation at a primitive cube root of unity). Section~\ref{sec:norms} answers (ii). Its main tool is the formula expressing the norm of $g(\theta)$ as a product over the roots of $g$ (Lemma~\ref{lem:norm}). Section~\ref{sec:np} refines this using Newton polygons at a Gaussian prime.

The same reasoning has a local version, developed in Section~\ref{sec:local}. For $F=A\Phi^m+p^k$ there is a single irreducible $p$-adic factor that accounts for all $m\deg\Phi$ roots lying above $\Phi$. Any rational factor of $F$ not containing this $p$-adic factor must therefore take a unit value at a root of $\Phi$ (Proposition~\ref{prop:unitres}). This yields the exact tests of Corollaries~\ref{cor:twoeval}--\ref{cor:quadA}. Section~\ref{sec:family} applies them to the family $x(x^2+1)^m+p^k$. In Section~\ref{sec:arith} the same Newton polygons give the ramification of $p$, a $p$-integral basis, and the power of $p$ in the discriminant. Section~\ref{sec:questions} collects a conjecture, computations and open questions. Appendix~\ref{app:A} contains the case analysis postponed from Section~\ref{sec:finite}.

\subsection*{Relation to the literature}
Irreducibility criteria based on prime values at integers, and their prime-power variants, are surveyed in~\cite{Th07} and developed in~\cite{Gu13,BBZ11}. Prime values in imaginary quadratic rings appear in~\cite{SRL17}. The norm and derivative tests below follow the resultant and admissible-divisor methods of~\cite{Bo25,BBBC22}. The local tools are the Newton polygon product theorem of Dumas~\cite{Du06,Bo15}, factor-degree criteria of Schönemann type~\cite{We13,KK11,JK17,Ja20,JS20}, and Ore's factorization and index theorems in the form given in~\cite{EMN12}. Our contribution is a set of explicit factor tests and arithmetic formulas, with complete proofs.

\subsection*{Conventions}
\emph{Irreducible} means irreducible over $\Q$ unless another field is named. A factor of a primitive polynomial may be taken primitive, and a factor of a monic polynomial may be taken monic. Counts of factors and products over roots include multiplicity. For a prime $p$, a bar denotes reduction modulo $p$ (or modulo the relevant prime), and $v_p$ is the $p$-adic valuation with $v_p(p)=1$.

\section{What evaluation at \texorpdfstring{$i$}{i} determines}\label{sec:eval}

Write $\Nm(u+vi)=u^2+v^2$ and $\mu_4=\{1,-1,i,-i\}$. The ring $\Zi$ is Euclidean and its unit group is $\mu_4$. An element whose norm is a rational prime is a Gaussian prime. A rational prime $p$ remains prime in $\Zi$ exactly when $p\equiv3\pmod 4$; this follows from $\Zi/(p)\cong\F_p[x]/(x^2+1)$. When we list the divisors of a Gaussian integer, we include all associates.

\begin{lemma}[Unit values]\label{lem:unit}
Every $g\in\Z[x]$ can be written uniquely as $g=(x^2+1)q+u+vx$ with $q\in\Z[x]$ and $u,v\in\Z$. Then $g(i)=u+vi$. In particular
\begin{equation}\label{eq:unit}
g(i)\in\mu_4 \iff g=(x^2+1)q+\rho \quad\text{with } q\in\Z[x],\ \rho\in\{1,-1,x,-x\}.
\end{equation}
\end{lemma}

\begin{proof}
Divide by the monic polynomial $x^2+1$ and evaluate at $i$.
\end{proof}

If $f(i)$ is a Gaussian prime, then in every factorization $f=gh$ in $\Z[x]$ exactly one of $g(i)$, $h(i)$ is a unit. The factor with the unit value may have positive degree. For example, $f=(x-2)(x^2-x+1)$ has $f(i)=1+2i$, a Gaussian prime, and the second factor takes the unit value $-i$ at $i$. At the other extreme, $f(i)=0$ means exactly that $x^2+1$ divides $f$, as in $x^4+3x^2+2=(x^2+1)(x^2+2)$.

\section{Finite Gaussian factor tests}\label{sec:finite}

\subsection{One evaluation point}

Let $g$ be monic of degree $e\le3$. Writing out $g(i)$ gives
\[
\begin{array}{lll}
\toprule
e & g & g(i)\\
\midrule
1 & x+t & t+i\\
2 & x^2+sx+t & (t-1)+si\\
3 & x^3+sx^2+tx+c & (c-s)+(t-1)i\\
\bottomrule
\end{array}
\]
If $g(i)=u+vi$ is prescribed, the coefficients of $g$ are therefore determined, except for the constant term $c$ when $e=3$. This leads to the following test.

\begin{theorem}[Finite divisor test]\label{thm:finite}
Let $f\in\Z[x]$ be monic of degree $n$ with $2\le n\le7$ and $f(0)f(i)\ne0$. Let $\mathcal C$ be the set of the following polynomials, where $u+vi$ runs over the divisors of $f(i)$ in $\Zi$:
\begin{enumerate}[label=(\alph*)]
\item $x+u$, for each divisor with $v=1$;
\item $x^2+vx+(u+1)$, for each divisor, provided $n\ge4$;
\item $x^3+(c-u)x^2+(v+1)x+c$, for each divisor and each integer $c$ dividing $f(0)$, provided $n\ge6$.
\end{enumerate}
The set $\mathcal C$ is finite, and $f$ is reducible if and only if some member of $\mathcal C$ divides $f$.
\end{theorem}

\begin{proof}
$\mathcal C$ is finite because $f(i)$ has finitely many divisors (each has norm at most $\Nm(f(i))$) and $f(0)\ne0$ has finitely many divisors.

Suppose $f$ is reducible and let $g$ be a monic factor of smallest positive degree $e$. Then $e\le\lfloor n/2\rfloor\le3$, $g(0)\mid f(0)$ and $g(i)\mid f(i)$. Put $g(i)=u+vi$. By the table above, $g$ is the polynomial in (a), (b) or (c) for $e=1,2,3$ respectively; in case (c) its constant term $c=g(0)$ divides $f(0)$. The conditions $n\ge4$ and $n\ge6$ express $e\le\lfloor n/2\rfloor$. Conversely, every member of $\mathcal C$ has degree between $1$ and $n-1$, so if one divides $f$, then $f$ is reducible.
\end{proof}

\begin{corollary}\label{cor:finite}
Keep the hypotheses of Theorem~\ref{thm:finite}. Assume either that $f(i)$ is a unit, or that $f(i)=a\in\Z\setminus\{0\}$ and every prime dividing $a$ is $\equiv3\pmod4$. Let $D=\{1\}$ in the first case and let $D$ be the set of positive divisors of $|a|$ in the second. Then:
\begin{enumerate}[label=(\alph*)]
\item if $n\in\{2,3\}$, $f$ is irreducible;
\item if $n\in\{4,5\}$, $f$ is reducible if and only if it is divisible by one of $x^2+1\pm d$ or $x^2\pm dx+1$ with $d\in D$;
\item if $n\in\{6,7\}$, $f$ is reducible if and only if it is divisible by one of the quadratics in (b) or by one of the cubics of Theorem~\ref{thm:finite}(c) with $u+vi\in\bigcup_{d\in D}d\mu_4$.
\end{enumerate}
\end{corollary}

\begin{proof}
Every prime factor of $a$ is inert in $\Zi$, so by unique factorization the divisors of $f(i)$ are exactly the elements of $d\mu_4=\{\pm d,\pm di\}$ with $d\in D$. The only one with imaginary part $1$ is $i$ (with $d=1$), which gives the linear candidate $x$; it is excluded by $f(0)\ne0$. This proves (a). In (b) and (c), the divisors $\pm d$ give $x^2+1\pm d$ and the divisors $\pm di$ give $x^2\pm dx+1$.
\end{proof}

For instance $x^2+x+1$ and $x^3+x^2+2x+1$ take the value $i$, and $x^2+4$ and $x^3+x^2+x+4$ take the value $3$; all four are irreducible by part~(a). The quartic $(x^2+2)^2$ takes the value $1$ and has the quadratic divisor $x^2+1+1$ predicted by part~(b).

\begin{example}\label{ex:quartic}
Let $f=x^4+x^3+x^2+x+3$, so $f(i)=3$ and $f(0)=3$. Among the candidates $x^2+1\pm d$, $x^2\pm dx+1$ with $d\in\{1,3\}$, those whose constant term divides $3$ are $x^2+x+1$, $x^2-x+1$, $x^2+3x+1$, $x^2-3x+1$. The remainders of $f$ upon division by them are $x+3$, $x+1$, $-15x-3$, $33x-9$. None is zero, so $f$ is irreducible.
\end{example}

Gaussian prime values occur for irreducible polynomials of every degree: take $x+1$ in degree one, and $x^n+2x+2$ for $n\ge2$. The latter is Eisenstein at $2$, and its value $i^n+2+2i$ has norm $5$ or $13$.

\subsection{A family attached to one Gaussian prime}

\begin{theorem}\label{thm:family}
Let $a,b\in\Z$ with $ab\ne0$ and $a\ne-1$, and suppose $a+bi$ is a Gaussian prime. Put
\[
F_0=x^2+bx+a+1,\qquad F_1=F_0+2bx^3,\qquad F_2=F_1-2ax^4 .
\]
Then $F_0$ and $F_2$ are irreducible, and the cubic $F_1$ is reducible exactly when
\[
(a,b)\in\{(1,1),\,(1,-1),\,(-2,1),\,(-2,-1)\}.
\]
\end{theorem}

\begin{proof}
All three polynomials are primitive, because the coefficient of $x^2$ is $1$, and they have the nonzero constant term $a+1$. Their values at $i$ are $a+bi$, $a-bi$ and $-a-bi$, all Gaussian primes. Since $a+bi$ is a Gaussian prime and $ab\ne0$, we have $\gcd(a,b)=1$. Put $L=a^2+b^2$.

\emph{$F_0$.} A factorization of the monic quadratic $F_0$ consists of two monic linear factors, one of which takes a unit value at $i$ (Section~\ref{sec:eval}). By Lemma~\ref{lem:unit} the only such factor is $x$, which does not divide $F_0$ because $a+1\ne0$.

\emph{$F_1$.} A factorization of the cubic $F_1$ contains a primitive linear factor $ux+v$ with $u\ne0$; also $v\ne0$ because $F_1(0)\ne0$. Since $u,v$ are both nonzero, $v+ui$ is not a unit, so it is an associate of $a-bi$. The four associates give only two possible roots $-v/u$, namely $a/b$ and $-b/a$. Direct substitution gives
\[
b^2F_1(a/b)=(2a+1)L,\qquad a^3F_1(-b/a)=L\bigl(a(a+1)-2b^2\bigr).
\]
The first value is never zero. The second vanishes exactly when $a(a+1)=2b^2$. Since $\gcd(a,b)=1$, this forces $a\mid2$, and checking $a\in\{1,2,-2\}$ leaves $(a,b)=(1,\pm1)$ and $(-2,\pm1)$, where
\[
F_1=(bx+1)(2x^2-bx+2)\quad(a=1),\qquad F_1=(2bx-1)(x^2+bx+1)\quad(a=-2).
\]

\emph{$F_2$, linear factors.} As for $F_1$, a linear factor must have root $b/a$ or $-a/b$, and
\[
a^2F_2(b/a)=(a+1)L,\qquad b^4F_2(-a/b)=L(b^2-2a^3).
\]
The first is nonzero. If $b^2=2a^3$ then $a\mid b^2$ forces $a=\pm1$, and neither $b^2=2$ nor $b^2=-2$ is possible.

\emph{$F_2$, two quadratic factors.} Let $G$ be the factor with unit value at $i$ and $Ax^2+Bx+C$ the other. By \eqref{eq:unit}, either $G=n(x^2+1)+\varepsilon x$ or $G=n(x^2+1)+\delta$, with $n\ne0$ and $\varepsilon,\delta\in\{\pm1\}$.

In the first case, comparing coefficients of $F_2=-2ax^4+2bx^3+x^2+bx+(a+1)$ gives
\[
nA=-2a,\quad nB+\varepsilon A=2b,\quad nC+\varepsilon B+nA=1,\quad \varepsilon C+nB=b,\quad nC=a+1.
\]
The third and fifth equations give $B=\varepsilon a$. Doubling the fourth equation and comparing with the second gives $nB+2\varepsilon C=\varepsilon A$, hence $A-2C=\varepsilon nB=na$. Multiplying by $n$ yields $-2a-2(a+1)=n^2a$, that is $a(n^2+4)=-2$, which is impossible since $n^2+4\ge5$.

In the second case the coefficients of $x^3$ and $x$ give $nB=2b$ and $(n+\delta)B=b$. Since $B\ne0$, these give $n=-2\delta$. Then $A=\delta a$ and $C=-\delta(a+1)$, and the coefficient of $x^2$ becomes $nC+(n+\delta)A=a+2$. It must equal $1$, so $a=-1$, which is excluded.
\end{proof}

The hypotheses matter. For $a=-1$ all three polynomials are divisible by $x$; and for $a=-3$, $b=0$ (so $a+bi=-3$ is a Gaussian prime, but $ab=0$) one has $F_2=(3x^2+2)(2x^2-1)$.

The construction can be continued by two more steps.

\begin{theorem}\label{thm:family2}
Under the hypotheses of Theorem~\ref{thm:family}, the polynomials
\[
F_3=F_2+2bx^5,\qquad F_4=F_3-2ax^6
\]
are irreducible. Their values $F_3(i)=-a+bi$ and $F_4(i)=a+bi$ are again Gaussian primes.
\end{theorem}

The proof follows the same pattern, but more splittings must be examined: in degree five, a quadratic--cubic split, with either factor taking the unit value; in degree six, also a cubic--cubic split and a quadratic--quartic split. The coefficient computations are given in Appendix~\ref{app:A}.

\subsection{Two evaluation rings}

\begin{proposition}\label{prop:CRT}
Let $\omega^2+\omega+1=0$ and $M=(x^2+1)(x^2+x+1)$. Evaluation induces a ring isomorphism
\[
\Z[x]/(M)\xrightarrow{\ \sim\ }\Zi\times\Z[\omega],\qquad g\longmapsto\bigl(g(i),g(\omega)\bigr).
\]
Let $f\in\Z[x]$ be monic of degree $n$ with $2\le n\le9$ and $f(i)f(\omega)\ne0$. For each divisor $u+vi$ of $f(i)$ in $\Zi$ and each divisor $s+t\omega$ of $f(\omega)$ in $\Z[\omega]$, let $\rho$ be the remainder modulo $M$ of
\[
-x(x^2+x+1)(u+vx)+(1+x)(x^2+1)(s+tx).
\]
Then $f$ is reducible if and only if, for some such choice, one of $\rho$ and $M+\rho$ is monic, has degree between $1$ and $\lfloor n/2\rfloor$, and divides $f$.
\end{proposition}

\begin{proof}
The identity $(1+x)(x^2+1)-x(x^2+x+1)=1$ shows that $(x^2+1)$ and $(x^2+x+1)$ are comaximal. The polynomial $E_1=-x(x^2+x+1)$ is $\equiv1$ modulo $x^2+1$ and $\equiv0$ modulo $x^2+x+1$, and $E_2=(1+x)(x^2+1)$ has the opposite property. Hence the displayed polynomial is the inverse image of $(u+vi,\,s+t\omega)$, and the Chinese remainder theorem gives the isomorphism. Both divisor sets are finite because the norms $u^2+v^2$ and $s^2-st+t^2$ are positive definite.

If $f$ is reducible, it has a monic factor $g$ of degree $e$ with $1\le e\le\lfloor n/2\rfloor\le4$, and $g(i)\mid f(i)$, $g(\omega)\mid f(\omega)$. With $(u+vi,s+t\omega)=(g(i),g(\omega))$, the polynomial $\rho$ is the remainder of $g$ modulo $M$. If $e\le3$ then $g=\rho$; if $e=4$ then the quotient of $g$ by the monic quartic $M$ is $1$, so $g=M+\rho$. The converse is clear.
\end{proof}

\subsection{Several evaluation points}

For $S\subseteq\Z$ let $P_S(f)$ and $U_S(f)$ denote the number of $t\in S$ for which $f(t+i)$ is a Gaussian prime, respectively a unit.

\begin{theorem}[Counting prime and unit values]\label{thm:count}
Let $f\in\Z[x]$ be reducible of degree $n$. Then
\[
P_\Z(f)+2U_\Z(f)\le2n .
\]
If moreover any two distinct elements of $S\subseteq\Z$ differ by more than $2$, then $P_S(f)+2U_S(f)\le n$.
\end{theorem}

\begin{proof}
Write $f=gh$ with both degrees positive. If $f(t+i)$ is prime, at least one of $g(t+i)$, $h(t+i)$ is a unit; if $f(t+i)$ is a unit, both are. Hence
\[
P_S(f)+2U_S(f)\le U_S(g)+U_S(h).
\]
Let $e=\deg g$. The polynomial $g(T+i)g(T-i)-1$ lies in $\Z[T]$ and has degree $2e$ (its leading coefficient is $\lc(g)^2$). It vanishes whenever $g(t+i)$ is a unit, so $U_\Z(g)\le2e$.

Now let $S$ be as in the second statement, and suppose $\varepsilon=g(t+i)$ and $\eta=g(t'+i)$ are units with $t,t'\in S$. Since $(t+i)-(t'+i)=t-t'$ divides $g(t+i)-g(t'+i)$ in $\Zi$, a nonzero difference $\varepsilon-\eta$ would have absolute value at least $|t-t'|>2$. But $|\varepsilon-\eta|\le2$, so $\varepsilon=\eta$. All unit values of $g$ on $S$ are therefore roots of the single nonzero polynomial $g(T+i)-\varepsilon$ of degree $e$, and $U_S(g)\le e$. The same bounds hold for $h$, and adding them gives both claims.
\end{proof}

For $f=x^2+x+1$ the values at $i$ and $3+i$ are $i$ and $12+7i$, and $12+7i$ has prime norm $193$. With $S=\{0,3\}$ this gives $P_S(f)+2U_S(f)=3>2$, so $f$ is irreducible. This is a Gaussian version of the counting arguments surveyed in~\cite{Th07}.

\begin{theorem}[Gaussian interpolation]\label{thm:interp}
Let $f\in\Z[x]$ be monic of degree $n\ge2$ and put $d=\lfloor n/2\rfloor$. Choose distinct integers $t_1,\dots,t_r$ with $2r\ge d$ and $f(t_j+i)\ne0$. For each $e$ with $1\le e\le d$ and each tuple $(\gamma_1,\dots,\gamma_r)$ of Gaussian integers with $\gamma_j\mid f(t_j+i)$, there is at most one monic $g\in\Q[x]$ of degree $e$ with $g(t_j+i)=\gamma_j$ for all $j$. The polynomial $f$ is reducible if and only if one of the interpolants obtained in this way lies in $\Z[x]$ and divides $f$.
\end{theorem}

\begin{proof}
Since $g$ has real coefficients, the conditions force also $g(t_j-i)=\red{\gamma_j}$ (complex conjugate). The difference of two monic solutions has degree less than $e$ and vanishes at the $2r\ge e$ distinct points $t_j\pm i$, so it is zero. Conversely, a monic integral factor of degree $e\le d$ supplies its own tuple of values. This is Kronecker's method~\cite[\S9]{TY16} with conjugate pairs of nodes.
\end{proof}

\begin{example}\label{ex:interp}
Let $f=x^4+x^2+3x+2$. Then $f(i)=2+3i$ and $f(2+i)=4+31i$, with prime norms $13$ and $977$. A linear factor $x+c$ would need $c\mid2$ and $c^2+1\in\{1,13\}$, which is impossible. By Theorem~\ref{thm:finite}(b), the quadratic candidates coming from the divisors of $f(i)$ whose constant term divides $f(0)=2$ are
\[
x^2+x+1,\quad x^2-x+1,\quad x^2+2,\quad x^2-3x-1,\quad x^2+2x-2 .
\]
Their values at $2+i$ have norms $61,13,41,17,61$. None of these divides the prime $977$, so $f$ is irreducible.

It is essential to use \emph{all} divisors at every node, and not only the unit values. For $(x^2+x+1)(x^2-3x+3)$ the values at $i$ and $2+i$ are the Gaussian primes $3+2i$ and $-5+6i$, and the unit value is supplied by different factors at the two nodes.
\end{example}

\section{Norms and admissible factor values}\label{sec:norms}

Throughout this section $\theta$ is an algebraic integer of degree $d$ with minimal polynomial $M$. Put $L=\Q(\theta)$, $R=\Z[\theta]$ and $\nu(z)=|\Nm_{L/\Q}(z)|$. For nonzero $z\in R$, $\nu(z)$ is a positive integer, and $z\in R^\times$ exactly when $\nu(z)=1$; indeed $\Nm_{L/\Q}(z)$ is the determinant of multiplication by $z$ on the free $\Z$-module $R$.

\begin{lemma}\label{lem:norm}
If $g=c\prod_{j=1}^{e}(x-\alpha_j)\in\Z[x]$, then
\begin{equation}\label{eq:norm}
\Nm_{L/\Q}\bigl(g(\theta)\bigr)=\Res(M,g)=(-1)^{de}c^d\prod_{j=1}^{e}M(\alpha_j),\qquad
\nu\bigl(g(\theta)\bigr)=|c|^d\prod_{j=1}^{e}|M(\alpha_j)|.
\end{equation}
\end{lemma}

\begin{proof}
Let $\theta_1,\dots,\theta_d$ be the conjugates of $\theta$. The norm is $\prod_r g(\theta_r)$, which equals $\Res(M,g)$ because $M$ is monic. Interchanging the products over $r$ and $j$ and using $\prod_r(\theta_r-\alpha_j)=(-1)^dM(\alpha_j)$ gives the formula.
\end{proof}

For $\theta=i$, \eqref{eq:norm} reads $\Nm(g(i))=g(i)g(-i)=|c|^2\prod_j|\alpha_j^2+1|$.

\begin{definition}
For $0\ne z\in R$ put
\[
B_R(z)=\max_{\substack{u,v\in R\\ uv=z}}\min\{\nu(u),\nu(v)\}.
\]
\end{definition}

The maximum exists even if $R^\times$ is infinite, since every $\nu(u)$ divides $\nu(z)$. Thus $B_R(z)$ is the largest possible value of the smaller norm in a factorization of $z$. In particular $B_R(z)\le D(\nu(z))$, where $D(N)$ denotes the largest divisor of $N$ not exceeding $\sqrt N$; this integer threshold appears in~\cite[Lemma~2.9 and Corollary~2.13]{Bo25}.

\begin{theorem}[Divisor-norm criterion]\label{thm:divnorm}
Let $f\in\Z[x]$ be primitive of degree at least $2$ with $f(\theta)\ne0$. Let $s\ge1$ be a lower bound for the degrees of the nonconstant factors of $f$ in $\Z[x]$. If every complex root $\alpha$ of $f$ satisfies
\[
|M(\alpha)|>B_R\bigl(f(\theta)\bigr)^{1/s},
\]
then $f$ is irreducible.
\end{theorem}

\begin{proof}
Put $B=B_R(f(\theta))\ge1$. If $f=gh$ with both factors nonconstant, then by definition of $B$ one of them, say $g$, satisfies $\nu(g(\theta))\le B$. On the other hand $g$ has $e=\deg g\ge s$ roots, all roots of $f$, so \eqref{eq:norm} gives $\nu(g(\theta))>B^{e/s}\ge B$, a contradiction.
\end{proof}

One may always take $s=1$, and $s=2$ once rational roots have been excluded. Reduction modulo a prime not dividing $\lc(f)$ can give a larger $s$, since the degree of each factor is a sum of degrees of irreducible factors modulo that prime.

\begin{corollary}[Prime-power values]\label{cor:primepower}
Let $f,\theta,s$ be as in Theorem~\ref{thm:divnorm}. Suppose $f(\theta)=\delta\pi^k$, where $\pi$ is a prime element of $R$, $\delta\in R$ and $k\ge1$. If $k>1$, assume also $\pi\nmid f'(\theta)$. If every root $\alpha$ of $f$ satisfies $|M(\alpha)|>\nu(\delta)^{1/s}$, then $f$ is irreducible.
\end{corollary}

\begin{proof}
Let $f=gh$ with both factors nonconstant. We claim that one of $g(\theta),h(\theta)$ divides $\delta$. If $k=1$, then $\pi$ divides one value, say $g(\theta)=\pi g_1$, and $g_1h(\theta)=\delta$. If $k>1$, the relation $f'(\theta)=g'(\theta)h(\theta)+g(\theta)h'(\theta)$ shows that $\pi$ does not divide both values; say $\pi\nmid h(\theta)$. Since $\pi$ is prime, it divides $g(\theta)$, and cancelling $\pi$ repeatedly gives $g(\theta)=\pi^kg_k$ with $g_kh(\theta)=\delta$. In either case the value dividing $\delta$ has norm at most $\nu(\delta)$, which contradicts \eqref{eq:norm} as in the previous proof.
\end{proof}

The point of Corollary~\ref{cor:primepower} is that it only bounds the factorizations of $f(\theta)$ that can come from factorizations of $f$. The unrestricted quantity is larger: already $B_R(\pi^2)=\nu(\pi)$. If $f(\theta)$ is irreducible in $R$, then $B_R(f(\theta))=1$. For $\theta=t\in\Z$ and $s=1$, the root condition of Corollary~\ref{cor:primepower} becomes $|\alpha-t|>|\delta|$, as in~\cite{Gu13,BBZ11}.

At $\theta=i$ the root condition can be checked from the coefficients.

\begin{lemma}[Coefficient test]\label{lem:coef}
Let $f=\sum_{j=0}^na_jx^j$, $C\ge1$, $s\ge1$, and put $r=(1+C^{1/s})^{1/2}$. If
\begin{equation}\label{eq:coef}
|a_0|>\sum_{j=1}^n|a_j|\,r^{\,j},
\end{equation}
then every root $\alpha$ of $f$ satisfies $|\alpha^2+1|>C^{1/s}$.
\end{lemma}

\begin{proof}
If $|\alpha^2+1|\le C^{1/s}$, then $|\alpha|^2\le1+C^{1/s}$, so $|\alpha|\le r$. Then $|a_0|=|\sum_{j\ge1}a_j\alpha^j|\le\sum_{j\ge1}|a_j|r^j$, contradicting \eqref{eq:coef}.
\end{proof}

\begin{remark}
If $\Nm(f(i))=pq$ with $p$ a rational prime, then $B_{\Zi}(f(i))\le q$. Indeed, if $uv=f(i)$ then $\Nm(u)\Nm(v)=pq$, and whichever of the two norms is not divisible by $p$ divides $q$ (if both are divisible by $p$, then $p\mid q$ and either norm divides $q$). Compare~\cite[Theorem~5.3]{Bo25}.
\end{remark}

\begin{example}
Let $p\equiv3\pmod4$ be prime, $m\ge1$, and $c=p-(-1)^m$. Then $x^{2m}+c$ takes the value $p$ at $i$, which is a Gaussian prime, so $B_{\Zi}(p)=1$. Lemma~\ref{lem:coef} with $C=s=1$ requires $c>2^m$. Hence $x^{2m}+c$ is irreducible whenever $c>2^m$.
\end{example}

The derivative can be used to restrict the possible pairs of factor values.

\begin{definition}
For $z,w\in\Zi$ with $z\ne0$, define the \emph{Gaussian admissible-divisor bound}
\[
\Bad(z,w)=\max\bigl\{\min\{\Nm(D),\Nm(E)\}\ :\ DE=z,\ \gcd(D,E)\mid w\bigr\},
\]
where the greatest common divisor is defined up to a unit. This is the Gaussian form of~\cite[Definition~1.1]{BBBC22}.
\end{definition}

For example, $12$ is associated to $(1+i)^4\cdot3$, so all divisor norms have the form $2^j3^{2t}$ with $0\le j\le4$, $0\le t\le1$. The admissible splitting $12=3\cdot4$ (with $\gcd(3,4)=1\mid2$) gives the value $9$. No divisor norm lies in $(9,\sqrt{\Nm(12)}]=(9,12]$, so $\Bad(12,2)=9$.

\begin{theorem}\label{thm:Bad}
Let $f$ and $s$ be as in Theorem~\ref{thm:divnorm}, with $\theta=i$. If every root of $f$ satisfies
\[
|\alpha^2+1|>\Bad\bigl(f(i),f'(i)\bigr)^{1/s},
\]
then $f$ is irreducible. Moreover, if $f(i)=\delta\pi^k$ with $\pi$ a Gaussian prime, $k\ge1$ and $\pi\nmid\delta$, then
\[
\Bad\bigl(f(i),f'(i)\bigr)\le\Nm(\delta)\Nm(\pi)^{\rho},\qquad\rho=\min\{v_\pi(f'(i)),\lfloor k/2\rfloor\},
\]
with equality if $\delta$ is a unit. (Here $v_\pi(0)=+\infty$.)
\end{theorem}

\begin{proof}
If $f=gh$ in $\Z[x]$, every common divisor of $g(i)$ and $h(i)$ divides $g'(i)h(i)+g(i)h'(i)=f'(i)$. Hence $(g(i),h(i))$ is an admissible pair, and the smaller of the two norms is at most $\Bad$. As in Theorem~\ref{thm:divnorm}, \eqref{eq:norm} makes both norms strictly larger, a contradiction.

For the bound, let $(D,E)$ be an admissible pair and let $D$ be the member with the smaller $\pi$-valuation $t$. Then $t\le\lfloor k/2\rfloor$ and $t=v_\pi(\gcd(D,E))\le v_\pi(f'(i))$, so $t\le\rho$. Moreover $D/\pi^t$ divides $\delta$, so $\Nm(D)\le\Nm(\delta)\Nm(\pi)^\rho$. If $\delta$ is a unit, the pair $(\pi^\rho,\delta\pi^{k-\rho})$ is admissible and attains the bound.
\end{proof}

\begin{example}\label{ex:Bad}
Let $f=x^4+8x^2+88$. It is positive on $\mathbb R$, so it has no rational root and we may take $s=2$. We have $f(i)=81=3^4$ and $f'(i)=12i$, so Theorem~\ref{thm:Bad} with $\pi=3$, $k=4$, $\rho=1$ gives $\Bad=9$. The roots satisfy $\alpha^2=-4\pm6\sqrt2\,i$, hence $|\alpha^2+1|=9>\sqrt9$, and $f$ is irreducible. By contrast, the unrestricted bound $B_{\Zi}(81)$ and the integer bound $D(\Nm(81))$ both equal $81$; the resulting threshold $\sqrt{81}=9$ is not strictly exceeded.
\end{example}

\begin{theorem}[Factor count]\label{thm:count2}
Let $f\in\Z[x]$ be primitive and nonconstant, and suppose every root satisfies $|\alpha^2+1|>1$. Then the number of irreducible factors of $f$ is at most $\Omega_{\Zi}(f(i))$, the number of Gaussian prime factors of $f(i)$ counted with multiplicity.
\end{theorem}

\begin{proof}
By \eqref{eq:norm}, each nonconstant factor $g$ has $\Nm(g(i))>1$, so $g(i)$ is not a unit and uses up at least one Gaussian prime factor of $f(i)$.
\end{proof}

Equality occurs for $(x^2+4)(x^2+8)$: the factor values are the Gaussian primes $3$ and $7$, so $\Omega_{\Zi}(21)=2$, whereas the rational norm $441=3^27^2$ has four prime factors.

\section{Newton polygons at a Gaussian prime}\label{sec:np}

Fix a Gaussian prime $\pi$ with residue field $\kappa=\Zi/(\pi)$, and expand $f$ around $i$:
\begin{equation}\label{eq:taylor}
f(i+T)=\sum_{j=0}^nc_jT^j,\qquad c_j=\frac{f^{(j)}(i)}{j!}\in\Zi .
\end{equation}
For $S\in\kappa[Y]\setminus\{0\}$ let $\Omega(S)$ be the number of irreducible factors of $S$ counted with multiplicity.

\begin{lemma}[Newton polygon product rule]\label{lem:product}
For $0\ne H=\sum_jh_jT^j\in\Zi[T]$ and $\lambda\in\Q$, put $w_\lambda(H)=\min_j\bigl(v_\pi(h_j)+\lambda j\bigr)$, and let $a_\lambda(H)$ and $b_\lambda(H)$ be the first and last indices at which the minimum is attained. Then $w_\lambda$, $a_\lambda$ and $b_\lambda$ are additive on products.
\end{lemma}

\begin{proof}
In the product $HK$, every term of the convolution has weight at least $w_\lambda(H)+w_\lambda(K)$. At the index $a_\lambda(H)+a_\lambda(K)$ exactly one term attains this weight, and no smaller index has a term attaining it. The same argument with last indices gives the claim for $b_\lambda$~\cite{Du06}.
\end{proof}

\begin{theorem}[Residual-polynomial criterion]\label{thm:residual}
Let $f\in\Z[x]$ be primitive of degree $n$ with $f(i)=\delta\pi^k$, $k\ge1$, $\pi\nmid\delta$. Suppose $1\le\ell\le n$ satisfies
\begin{equation}\label{eq:side}
v_\pi(c_\ell)=0,\qquad v_\pi(c_j)\ge\frac{k(\ell-j)}{\ell}\quad(0<j<\ell),
\end{equation}
so that the Newton polygon of $f(i+T)$ has a side from $(0,k)$ to $(\ell,0)$. Put $g=\gcd(\ell,k)$, $e=\ell/g$, $h=k/g$, and define the residual polynomial
\[
S(Y)=\sum_{t=0}^{g}\overline{c_{et}/\pi^{k-ht}}\;Y^t\in\kappa[Y].
\]
Suppose every nonconstant factor of $f$ in $\Z[x]$ has degree at least $s\ge1$, and every root of $f$ satisfies $|\alpha^2+1|>\Nm(\delta)^{1/s}$. Then $f$ has at most $\Omega(S)\le g$ irreducible factors. In particular, if $S$ is irreducible (for instance if $g=1$), then $f$ is irreducible.
\end{theorem}

\begin{proof}
Write $f=\prod_jf_j$ with $f_j\in\Z[x]$ irreducible, and $G_j(T)=f_j(i+T)=\sum_tu_{j,t}T^t$. Take $\lambda=k/\ell$. By \eqref{eq:side} we have $w_\lambda(f(i+T))=k$: the value $k$ is attained at $j=0$ and $j=\ell$, the indices $0<j<\ell$ give at least $k$, and the indices $j>\ell$ give more than $k$. So the first and last minimizing indices are $0$ and $\ell$. By Lemma~\ref{lem:product}, $a_\lambda(G_j)=0$ for all $j$, and therefore $q_j:=w_\lambda(G_j)=v_\pi(G_j(0))$. Also $\sum_jb_j=\ell$, where $b_j=b_\lambda(G_j)$.

In the coefficient $c_\ell$ of the product, the product $\prod_ju_{j,b_j}$ of the last minimizing coefficients is the only term of minimal weight. Since $c_\ell$ is a unit at $\pi$, so is each $u_{j,b_j}$. Hence $q_j=\lambda b_j=kb_j/\ell$. As $q_j$ is an integer and $\gcd(e,h)=1$, we get $b_j=er_j$ and $q_j=hr_j$ for some integer $r_j\ge0$.

Put $S_j(Y)=\sum_{t=0}^{r_j}\overline{u_{j,et}/\pi^{q_j-ht}}\,Y^t$. Its constant and leading coefficients are units, so $\deg S_j=r_j$. Reducing the convolution modulo $\pi$, only the terms lying on the side survive, and their indices are multiples of $e$; this gives $S=\prod_jS_j$.

Finally, if $r_j=0$, then $q_j=0$, so $f_j(i)$ is prime to $\pi$ and hence divides $\delta$. But \eqref{eq:norm} gives $\Nm(f_j(i))>\Nm(\delta)^{\deg f_j/s}\ge\Nm(\delta)$, a contradiction. So every $S_j$ has positive degree, and the number of factors is at most $\Omega(S)\le\deg S=g$.
\end{proof}

\begin{corollary}\label{cor:residualQi}
Under the coefficient hypotheses \eqref{eq:side} of Theorem~\ref{thm:residual}, if $\ell=n$, then $f$ has at most $\Omega(S)\le\gcd(n,k)$ irreducible factors over $\Q(i)$, and no condition on the roots is needed.
\end{corollary}

\begin{proof}
A polynomial that is primitive over $\Z$ is primitive over $\Zi$, because its coefficients already generate the unit ideal over $\Z$. Apply the argument of the theorem to a factorization into irreducible factors in $\Zi[x]$. Now $\sum_jb_j=n=\sum_j\deg G_j$ and $b_j\le\deg G_j$, so $b_j=\deg G_j>0$ for every factor, and every $S_j$ has positive degree.
\end{proof}

The analogous argument at $0$ over $\Z$, for a side whose height and length are coprime, is the Eisenstein--Dumas criterion~\cite{Bo15}.

\section{A local factor and its global complement}\label{sec:local}

In this section $A,\Phi\in\Z[x]$ are monic of degrees $r,d\ge1$, $p$ is a prime and $m,k\ge1$. We assume
\begin{equation}\label{eq:hyp}
\red\Phi\ \text{is irreducible in }\F_p[x],\qquad \red\Phi\nmid\red A,\qquad\gcd(m,k)=1,
\end{equation}
and put $F=A\Phi^m+p^k$.

\begin{theorem}\label{thm:local}
Under \eqref{eq:hyp}, $F$ has an irreducible factor of degree $dm$ over $\Q_p$. If $F$ is reducible over $\Q$, it has a monic factor $C\in\Z[x]$ with $1\le\deg C\le r$ and $\red C\mid\red A$.
\end{theorem}

\begin{proof}
Modulo $p$ we have $\red F=\red A\,\red\Phi^m$ with $\red A$ and $\red\Phi^m$ coprime. By Hensel's lemma $F=UH$ in $\Z_p[x]$ with $U,H$ monic, $\red U=\red A$ and $\red H=\red\Phi^m$. Let $\eta$ be a root of $H$ and $E=\Q_p(\eta)$. The residue of $\eta$ is a root of $\red\Phi$, so $d$ divides the residue degree $f(E/\Q_p)$; and $A(\eta)$ is a unit because $\red\Phi\nmid\red A$. From $A(\eta)\Phi(\eta)^m=-p^k$ we get $v_p(\Phi(\eta))=k/m$, whose reduced denominator is $m$; hence $m$ divides the ramification index $e(E/\Q_p)$. Therefore
\[
dm\le e(E/\Q_p)f(E/\Q_p)=[E:\Q_p]\le\deg H=dm,
\]
so $H$ is irreducible over $\Q_p$.

Now let $F=CC'$ be a nontrivial factorization into monic polynomials in $\Z[x]$. The irreducible $p$-adic factor $H$ divides one of them, say $C'$. Then $C$ divides $F/H=U$ in $\Z_p[x]$, so $\deg C\le r$ and $\red C\mid\red A$.
\end{proof}

\begin{proposition}[Unit resultant]\label{prop:unitres}
The factor $C$ in Theorem~\ref{thm:local} satisfies
\begin{equation}\label{eq:unitres}
|\Res(C,\Phi)|=1,\qquad|\Res(C,A)|=p^{k\deg C}.
\end{equation}
\end{proposition}

\begin{proof}
Let $\theta$ be a root of $\Phi$ and $R=\Z[\theta]$. The element $p$ is prime in $R$, since $R/pR\cong\F_p[x]/(\red\Phi)$ is a field. Since $C\mid F$ and $F(\theta)=p^k$, we have $C(\theta)\mid p^k$. Since $\red C\mid\red A$ and $\red A(\red\theta)\ne0$, also $C(\theta)\notin pR$. Cancelling $p$ successively shows $C(\theta)\in R^\times$; taking norms gives the first equality. For the second, multiply $A(\gamma)\Phi(\gamma)^m=-p^k$ over the roots $\gamma$ of the monic polynomial $C$ and use the first equality.
\end{proof}

\begin{corollary}[Two evaluations]\label{cor:twoeval}
Let $\Phi$ be monic of degree $d\ge2$ and irreducible modulo $p$, and let $\gcd(m,k)=1$. Then $x\Phi^m+p^k$ is irreducible if and only if
\begin{equation}\label{eq:twoeval}
\Phi(-p^k)^m\ne1\qquad\text{and}\qquad\Phi(p^k)^m\ne-1 .
\end{equation}
\end{corollary}

\begin{proof}
Take $A=x$; since $d\ge2$, $\red\Phi\ne x$, so \eqref{eq:hyp} holds. By Theorem~\ref{thm:local} a complementary factor is linear, $C=x-u$, and \eqref{eq:unitres} gives $|\Phi(u)|=1$ and $|u|=p^k$. Substituting $u=\pm p^k$ into $u\Phi(u)^m=-p^k$ gives exactly the two conditions. Conversely, if one of them fails, $x\mp p^k$ is a proper factor.
\end{proof}

For example, $x(x^3+x+1)^2+8$ is irreducible by this test at $p=2$. For $\Phi=x^2+x-1$ (irreducible modulo $2$) one has $\Phi(-2)=1$, and indeed $x\Phi^2+2=(x+2)(x^4-x^2+1)$.

\begin{corollary}[Finite test for a fixed multiplier]\label{cor:fixedA}
Let $p\equiv3\pmod4$ be prime, $\gcd(m,k)=1$, and $A=\sum_{j=0}^ra_jx^j$ monic of degree $r\ge1$ with $p\nmid\Nm(A(i))$. Then $F=A(x)(x^2+1)^m+p^k$ is reducible if and only if it is divisible by a monic $C\in\Z[x]$ with
\[
1\le t=\deg C\le r,\qquad C=(x^2+1)q+\rho,\quad\rho\in\{1,-1,x,-x\}.
\]
The candidates form a finite list depending only on $A$. Precisely, put
\[
H=\sum_{j=0}^r|a_j|\,2^{j/2},\qquad R_A=2+H+\sum_{j<r}|a_j|.
\]
Then reducibility forces $p^k\le H$, and the coefficient of $x^{t-j}$ in $C$ has absolute value at most $\binom tjR_A^{\,j}$ for $1\le j\le t$.
\end{corollary}

\begin{proof}
Since $p$ is inert in $\Zi$, $x^2+1$ is irreducible modulo $p$, and $p\nmid\Nm(A(i))$ means $\red{x^2+1}\nmid\red A$; so \eqref{eq:hyp} holds with $\Phi=x^2+1$. Proposition~\ref{prop:unitres} gives $\Nm(C(i))=1$, hence the stated form by \eqref{eq:unit}. Conversely every such divisor is proper, since $\deg F=r+2m>r$.

For finiteness, uniformly in $m$ and $k$: by \eqref{eq:norm} with $C$ monic, $1=\prod_{C(\gamma)=0}|\gamma^2+1|$. So some root has $|\gamma^2+1|\le1$, whence $|\gamma|\le\sqrt2$. Since $F(\gamma)=0$, we get $p^k=|A(\gamma)|\,|\gamma^2+1|^m\le|A(\gamma)|\le H$. Next, if $|z|>R_A$ then $|A(z)|\ge|z|^{r-1}\bigl(|z|-\sum_{j<r}|a_j|\bigr)>H\ge p^k$ and $|z^2+1|>1$, so $F(z)\ne0$. All roots of $F$, hence of $C$, have absolute value at most $R_A$, and the bound on the coefficients of $C$ follows from the elementary symmetric functions.
\end{proof}

For $r\le3$ there is a shorter test, namely the unit-valued rows of Theorem~\ref{thm:finite}. First test $x$. Then, as the degree allows, test $x^2+2$, $x^2+x+1$, $x^2-x+1$ (the remaining unit-valued quadratic $x^2$ is covered by $x$). For $r=3$ also test
\[
x^3+(c\mp1)x^2+x+c,\qquad x^3+cx^2+2x+c,\qquad x^3+cx^2+c,\qquad c\mid A(0)+p^k .
\]
The divisors $c$ in this cubic list depend on $p^k$; the coefficient bound of Corollary~\ref{cor:fixedA} gives a list that is uniform in $m$ and $k$.

\begin{corollary}[Quadratic multipliers]\label{cor:quadA}
Let $p\equiv3\pmod4$ be prime, $\gcd(m,k)=1$, $A=x^2+ux+w$ with $(u,w)\not\equiv(0,1)\pmod p$, and put $\sigma=(-1)^mp^k$. Then $F=A(x)(x^2+1)^m+p^k$ is reducible if and only if at least one row of the following table applies (with $\varepsilon\in\{\pm1\}$ in the last three rows):
\[
\begin{array}{lll}
\toprule
\text{factor} & \text{condition on } m & \text{condition on } (u,w)\\
\midrule
x & \text{all } m & w=-p^k\\
x^2+2 & \text{all } m & (u,w)=(0,\,2-\sigma)\\
x^2+\varepsilon x+1 & m\equiv0\pmod3 & (\varepsilon u,w)=(1,\,1-\sigma)\\
x^2+\varepsilon x+1 & m\equiv1\pmod3 & (\varepsilon u,w)=(1+\sigma,\,1+\sigma)\\
x^2+\varepsilon x+1 & m\equiv2\pmod3 & (\varepsilon u,w)=(1-\sigma,\,1)\\
\bottomrule
\end{array}
\]
\end{corollary}

\begin{proof}
Here $\Nm(A(i))=(w-1)^2+u^2$, which is prime to $p$ exactly when $(u,w)\not\equiv(0,1)$, because $-1$ is not a square modulo $p$. By Corollary~\ref{cor:fixedA} and the shorter test, the candidates are $x$, $x^2+2$ and $x^2\pm x+1$.

For $x$, evaluate at $0$: $F(0)=w+p^k$. Modulo $x^2+2$ we have $x^2+1\equiv-1$, so the remainder is $(-1)^m(ux+w-2)+p^k$, which vanishes exactly when $u=0$ and $w=2-\sigma$. For $x^2+x+1$, evaluate at $\omega$ and use $\omega^2+1=-\omega$: then $A(\omega)=(u-1)\omega+(w-1)$, and $F(\omega)=0$ is equivalent to
\[
(u-1)\omega+(w-1)=-\sigma\omega^{-m}.
\]
Since $\omega^{-m}$ equals $1$, $\omega^2=-1-\omega$ or $\omega$ according as $m\equiv0,1,2\pmod3$, comparing coordinates in the basis $1,\omega$ gives the last three rows with $\varepsilon=1$. The substitution $x\mapsto-x$ gives $\varepsilon=-1$.
\end{proof}

For $p=3$ and $m=k=1$ (so $\sigma=-3$) the table gives
\[
(x^2+5)(x^2+1)+3=(x^2+2)(x^2+4),\qquad(x^2-2x-2)(x^2+1)+3=(x^2+x+1)(x^2-3x+1).
\]
For $p=7$, $m=2$, $k=1$, the table shows that $(x^2+x+3)(x^2+1)^2+7$ is irreducible.

\section{The polynomials \texorpdfstring{$x(x^2+1)^m+p^k$}{x(x\^{}2+1)\^{}m+p\^{}k}}\label{sec:family}

Write $f_{m,k}=x(x^2+1)^m+p^k$, with the prime $p$ understood. It has degree $2m+1$.

\begin{proposition}\label{prop:large}
For every prime $p$, if $p^k>2^m$ then $f_{m,k}$ is irreducible.
\end{proposition}

\begin{proof}
If $f_{m,k}(\alpha)=0$ with $|\alpha|\le1$, then $p^k=|\alpha|\,|\alpha^2+1|^m\le2^m$. Hence every root satisfies $|\alpha|>1$. Apply Corollary~\ref{cor:primepower} with $\theta=0$ (so $M=x$ and $R=\Z$), $\pi=p$, $\delta=1$, $s=1$; the derivative condition holds because $f_{m,k}'(0)=1$. This also follows from the constant-term criterion of~\cite[Theorem~1]{SK19}.
\end{proof}

\begin{lemma}[Shape of a unit-constant factor]\label{lem:parity}
Let $p\equiv3\pmod4$, $g=\gcd(m,k)$ and $e=m/g$. If a monic factor $C$ of $f_{m,k}$ in $\Z[x]$ satisfies $C(0)=\pm1$, then $\deg C=2t$ with $e\mid t$, and
\[
C(i)=\varepsilon p^{tk/m}\quad\text{with }\varepsilon\in\mu_4\text{ and }\varepsilon^mi^t\in\{1,-1\}.
\]
In particular, $t$ is even if $m$ is even.
\end{lemma}

\begin{proof}
Modulo $p$, $\red C$ divides $x(x^2+1)^m$ and has nonzero constant term; since $x^2+1$ is irreducible modulo $p$, $\red C=(x^2+1)^t$ for some $t$. Over the unramified quadratic extension $\Q_p(i)$, write $C=C_+C_-$, where $C_+$ collects the $t$ roots reducing to $i$ and $C_-$ the $t$ roots reducing to $-i$. A root $i+\tau$ of $C_+$ satisfies
\[
\tau^mW(\tau)=-p^k,\qquad W(T)=(T+i)(T+2i)^m .
\]
Since $\tau$ is small, $W(\tau)$ is a unit, so $v_p(\tau)=k/m$. Also $C_-(i)$ is a unit at $p$. As $C(i)$ divides $f_{m,k}(i)=p^k$ in $\Zi$ and $p$ is inert, $C(i)=\varepsilon p^j$ with $\varepsilon\in\mu_4$ and $j=v_p(C_+(i))=tk/m$. Integrality of $j$ gives $m\mid tk$, that is $e\mid t$.

Next, $C_+(i)=\prod_\tau(-\tau)$, so multiplying $\tau^m=-p^k/W(\tau)$ over the $t$ roots and substituting $C_+(i)=C(i)/C_-(i)$ gives
\[
\varepsilon^m\prod_\tau W(\tau)=\pm C_-(i)^m .
\]
In the residue field, $W(\tau)$ reduces to $i(2i)^m$ and $C_-(i)$ to $(2i)^t$. After cancelling $(2i)^{tm}$ we find that $\varepsilon^mi^t$ reduces to $\pm1$. The fourth roots of unity remain distinct in odd characteristic, so $\varepsilon^mi^t=\pm1$. If $m$ is even, $\varepsilon^m=\pm1$, hence $i^t=\pm1$ and $t$ is even.
\end{proof}

\begin{theorem}[Reduction to coprime exponents]\label{thm:reduction}
For any prime $p$, write $g=\gcd(m,k)$, $e=m/g$ and $h=k/g$. Then
\[
x(x^2+1)^m+p^k\ \text{is irreducible}\iff y(y^{2g}+1)^e+p^h\ \text{is irreducible}.
\]
\end{theorem}

\begin{proof}
Let $\alpha$ be a root of the first polynomial and put $y=-p^h/(\alpha^2+1)^e$ (note $\alpha^2+1\ne0$). Using $(\alpha^2+1)^m=-p^k/\alpha$ we get
\[
y^g=(-1)^g\frac{p^k}{(\alpha^2+1)^m}=(-1)^{g+1}\alpha,
\]
so $y^{2g}=\alpha^2$ and $y(y^{2g}+1)^e=y(\alpha^2+1)^e=-p^h$. Conversely, if $y$ is a root of the second polynomial, put $\alpha=(-1)^{g+1}y^g$; then $\alpha^2=y^{2g}$ and
\[
\alpha(\alpha^2+1)^m=(-1)^{g+1}\bigl(y(y^{2g}+1)^e\bigr)^g=(-1)^{g+1}(-p^h)^g=-p^k ,
\]
and the first formula recovers $y$. Thus corresponding roots generate the same field. Both polynomials have degree $2m+1$, so one of them is irreducible exactly when its roots have degree $2m+1$, exactly when the other's do.
\end{proof}

Since $y^g=\pm\alpha$, the root $\alpha$ is an algebraic unit exactly when $y$ is; this is the situation of a factor with constant term $\pm1$ as in Lemma~\ref{lem:parity}.

\begin{corollary}\label{cor:family}
Let $p\equiv3\pmod4$. Each of the following conditions implies that $f_{m,k}$ is irreducible:
\begin{enumerate}[label=(\alph*)]
\item $\gcd(m,k)=1$;
\item $p^k>2^m$;
\item $\gcd(m,k)=2$ and $m\equiv2\pmod4$.
\end{enumerate}
In particular $f_{m,k}$ is irreducible for every $k$ when $m\le2$.
\end{corollary}

\begin{proof}
(a) Apply Corollary~\ref{cor:twoeval} with $\Phi=x^2+1$, which is irreducible modulo $p$; the conditions \eqref{eq:twoeval} hold since $\Phi(\pm p^k)=p^{2k}+1>1$.

(b) This is Proposition~\ref{prop:large}.

(c) Suppose $f_{m,k}=BC$ with $B,C$ monic and nonconstant. From $B(0)C(0)=p^k$ and $B'(0)C(0)+B(0)C'(0)=f_{m,k}'(0)=1$, $p$ does not divide both constant terms; say $p\nmid C(0)$, so $C(0)=\pm1$. Lemma~\ref{lem:parity} gives $\deg C=2t$ with $t\le m$, $(m/2)\mid t$ and $t$ even. Thus $t\in\{m/2,m\}$, and since $m/2$ is odd, $t=m$. Then $B$ is linear, so $f_{m,k}$ has an integer root, necessarily of the form $-u$ with $u>0$ and $u(u^2+1)^m=p^k$. This forces $u^2+1$ to be a power of $p$ greater than $1$, which is impossible because $-1$ is not a square modulo $p$.

Finally, if $m=1$ then (a) applies, and if $m=2$ then either (a) or (c) applies.
\end{proof}

\begin{example}\label{ex:family}
For $p=3$, $m=3$, $k=2$, the polynomial $f=x^7+3x^5+3x^3+x+9$ is irreducible by Corollary~\ref{cor:family}(a). Theorem~\ref{thm:residual} gives a second proof. The expansion \eqref{eq:taylor} is
\[
f(i+T)=9+8T^3-20iT^4-18T^5+7iT^6+T^7 ,
\]
so the Newton polygon at $\pi=3$ has a side from $(0,2)$ to $(3,0)$, with $\gcd(3,2)=1$ and therefore linear residual polynomial. For the root condition (with $\delta=1$, $s=1$): a root with $|\alpha^2+1|\le1$ would satisfy $|\alpha|\le\sqrt2$ and $9=|\alpha|\,|\alpha^2+1|^3\le\sqrt2$, which is false. Note that $c_3=8$ is a $3$-adic unit, whereas $f'''(i)=48$ is divisible by $3$; the divided derivatives in \eqref{eq:taylor} are essential.
\end{example}

\section{Arithmetic of the root fields}\label{sec:arith}

Let $F\in\Z[x]$ be monic irreducible, $\alpha$ a root, $K=\Q(\alpha)$, $d_K$ the discriminant of $K$, and $I_\alpha=[\OK:\Z[\alpha]]$. We use the standard identities~\cite{Mi20a}
\[
\disc(F)=I_\alpha^2\,d_K,\qquad\Nm_{K/\Q}\bigl(g(\alpha)\bigr)=\Res(F,g)\quad(g\in\Z[x]).
\]
For a prime $\fP$ of $K$, $v_\fP$ denotes the normalized valuation. A \emph{$p$-integral basis} is a set of integral elements forming a $\Z_p$-basis of $\OK\otimes\Z_p$.

\subsection*{Ore's theorem}
We recall the part of Ore's theorem that we need~\cite[Theorems~1.7 and~1.9]{EMN12}. For each irreducible factor of $\red F$ in $\F_p[x]$ choose a monic lift $\phi$, and write the $\phi$-adic expansion $F=\sum_ja_j\phi^j$ with $\deg a_j<\deg\phi$. Let $u_j$ be the minimum $p$-adic valuation of the coefficients of $a_j$ ($u_j=\infty$ if $a_j=0$). The \emph{principal polygon} consists of the sides of negative slope of the lower convex hull of the points $(j,u_j)$. For a side from $(s,u)$ to $(s+eg,u-hg)$ with $\gcd(e,h)=1$, the \emph{residual polynomial} over $\F_\phi=\F_p[x]/(\red\phi)$ is
\[
\sum_{t=0}^{g}\overline{a_{s+et}/p^{\,u-ht}}\;Y^t .
\]
If all residual polynomials, for all $\phi$, are separable, then $F$ is called \emph{$p$-regular}. In that case each irreducible factor $\psi$ of a residual polynomial gives a prime $\fP$ above $p$ with $\phi(\alpha)\in\fP$, ramification index $e$ and residue degree $\deg\phi\cdot\deg\psi$, and
\begin{equation}\label{eq:ore}
v_p(I_\alpha)=\sum_\phi\ind_\phi(F),
\end{equation}
where $\ind_\phi(F)$ is $\deg\phi$ times the number of lattice points with both coordinates positive lying on or below the principal polygon. The local factorization statement holds even before global irreducibility is known.

\begin{example}\label{ex:ore}
Let $\phi=x^2+1$ and $F=\phi^3-9\phi+27$. At $p=3$ the points $(0,3),(1,2),(3,0)$ lie on one side from $(0,3)$ to $(3,0)$, with residual polynomial $Y^3-Y+1$ over $\F_9$. If $u\in\F_9$ were a root, then $u^3=u-1$ and $u^9=(u-1)^3=u-2\ne u$, a contradiction. So the residual cubic is irreducible, $F$ is irreducible over $\Q_3$, and hence over $\Q$. Here the side has height and length $3$, which are not coprime.
\end{example}

\begin{theorem}\label{thm:arith}
Let $\Phi$ be monic of degree $d\ge2$ and irreducible modulo $p$, let $\gcd(m,k)=1$, and assume \eqref{eq:twoeval}, so that $F=x\Phi^m+p^k$ is irreducible. Put $\beta=\Phi(\alpha)$. Then there are exactly two primes above $p$, and
\begin{gather}
p\OK=\fP_0\fP_1^{\,m},\qquad(e_0,f_0)=(1,1),\quad(e_1,f_1)=(m,d),\label{eq:split}\\
(\alpha)=\fP_0^{\,k},\qquad(\beta)=\fP_1^{\,k},\qquad v_p(I_\alpha)=\frac{d(m-1)(k-1)}{2}.\label{eq:ideals}
\end{gather}
The $p$-part of the field discriminant is
\begin{equation}\label{eq:dK}
v_p(d_K)=d(m-1)+d\min\{k,\,m\,v_p(m)\},
\end{equation}
and a $p$-integral basis is
\begin{equation}\label{eq:basis}
\{1\}\cup\Bigl\{\frac{\alpha^j\beta^t}{p^{\lfloor kt/m\rfloor}}\ :\ 1\le j\le d,\ 0\le t<m\Bigr\}.
\end{equation}
\end{theorem}

\begin{proof}
Modulo $p$, $\red F=x\,\red\Phi^m$. Since $p\nmid\Phi(0)$, the $x$-adic expansion $F=p^k+\Phi(0)^mx+\cdots$ has principal side from $(0,k)$ to $(1,0)$. The $\Phi$-adic expansion is $F=p^k+x\Phi^m$ (note $\deg x<d$), with principal side from $(0,k)$ to $(m,0)$ and residual polynomial $1+\red xY$. Both residual polynomials are linear, so Ore's theorem gives \eqref{eq:split}. The $x$-polygon has no interior lattice points, and the $\Phi$-polygon gives
\[
v_p(I_\alpha)=d\sum_{t=1}^{m-1}\Bigl\lfloor\frac{kt}{m}\Bigr\rfloor=\frac{d(m-1)(k-1)}{2};
\]
the last equality holds because the residues $kt\bmod m$ ($1\le t\le m-1$) permute $1,\dots,m-1$.

From $\alpha\beta^m=-p^k$, only primes above $p$ can divide $\alpha$ or $\beta$. At $\fP_0$, $\beta$ is a unit and $v_{\fP_0}(p)=1$; at $\fP_1$, $\alpha$ is a unit and $v_{\fP_1}(p)=m$. The same equation gives $v_{\fP_0}(\alpha)=k$ and $v_{\fP_1}(\beta)=k$, which is \eqref{eq:ideals}.

For the basis, put $q_t=\lfloor kt/m\rfloor$. The element $\alpha^j\beta^t/p^{q_t}$ has valuation $jk-q_t\ge0$ at $\fP_0$ (since $q_t<k$) and $kt-mq_t\ge0$ at $\fP_1$, and it is integral at all other primes. The numerators $\alpha^j\beta^t$ together with $1$ are monic polynomials in $\alpha$ of the consecutive degrees $0,1,\dots,dm$, so they form a triangular basis of $\Z[\alpha]$. Dividing by the indicated powers of $p$ enlarges the lattice by the factor $p^{d\sum_tq_t}=p^{v_p(I_\alpha)}$, which is the full $p$-part of the index. Hence \eqref{eq:basis} is a $p$-integral basis.

Finally, $F'=\Phi^{m-1}(\Phi+mx\Phi')$. At $\fP_0$ the factor in parentheses is a unit (because $\beta$ is a unit and $\alpha\in\fP_0$), and so is $\beta^{m-1}$. At $\fP_1$, $\alpha$ is a unit, and so is $\Phi'(\alpha)$ because $\red\Phi$ is separable. The two summands $\beta$ and $m\alpha\Phi'(\alpha)$ have $\fP_1$-valuations $k$ and $m\,v_p(m)$. These are distinct: if $m>1$ they differ by coprimality (one is a multiple of $m$, the other is not), and if $m=1$ they are $k$ and $0$. Taking the norm of $F'(\alpha)$ gives
\[
v_p(\disc F)=dk(m-1)+d\min\{k,\,m\,v_p(m)\},
\]
and subtracting $2v_p(I_\alpha)$ gives \eqref{eq:dK}, including the case $p\mid m$.
\end{proof}

\begin{corollary}\label{cor:disc}
For $F=x(x^2+1)^m+p^k$, put $n=2m+1$ and $D=n^np^{2k}+(2m)^{2m}$. Then
\begin{equation}\label{eq:disc}
\disc F=(-1)^mp^{2k(m-1)}D .
\end{equation}
\end{corollary}

\begin{proof}
We have $F'=(x^2+1)^{m-1}(nx^2+1)$. The resultant of $F$ and $x^2+1$ is $F(i)F(-i)=p^{2k}$. For the second factor, at $r=\pm i/\sqrt n$ we have $r^2+1=2m/n$, and a direct computation gives $n^nF(i/\sqrt n)F(-i/\sqrt n)=D$. The sign of the discriminant of a monic polynomial of degree $n$ is $(-1)^{n(n-1)/2}=(-1)^m$.
\end{proof}

\begin{theorem}[Index away from $p$]\label{thm:indexaway}
Let $p$ be odd and assume $F=x(x^2+1)^m+p^k$ is irreducible. For every prime $\ell\ne p$,
\[
v_\ell(I_\alpha)=\Bigl\lfloor\frac{v_\ell(D)}2\Bigr\rfloor,\qquad v_\ell(d_K)=v_\ell(D)-2\Bigl\lfloor\frac{v_\ell(D)}2\Bigr\rfloor\in\{0,1\}.
\]
\end{theorem}

\begin{proof}
By \eqref{eq:disc} only primes $\ell\mid D$ matter. From the definition of $D$, such an $\ell$ is odd and divides neither $m$ nor $n=2m+1$. Since $\ell\mid\disc F$, $\red F$ has a repeated root $\gamma$ in $\red{\F}_\ell$. Then $\red F{}'(\gamma)=0$; as $F$ takes the value $p^k\ne0$ where $x^2+1=0$, we get $n\gamma^2+1=0$. Since $F(\gamma)+F(-\gamma)=2p^k\ne0$, at most one of $\pm\gamma$ is a root. So the repeated root is unique, hence fixed by Frobenius, and lies in $\F_\ell$. It is exactly double, because
\[
F''(\gamma)=2n\gamma(\gamma^2+1)^{m-1}\ne0,\qquad\gamma^2+1=2m/n .
\]
By Hensel's lemma, lift $\gamma$ to a root $\tilde\gamma\in\Z_\ell$ of $nx^2+1$. From $n^nF(\tilde\gamma)F(-\tilde\gamma)=D$ and $F(-\tilde\gamma)\in\Z_\ell^\times$ we get $v_\ell(F(\tilde\gamma))=u:=v_\ell(D)\ge1$. Choose $c\in\Z$ with $c\equiv\tilde\gamma\pmod{\ell^{u+1}}$. Since $F'(\tilde\gamma)=0$, the first three coefficients of the $(x-c)$-adic expansion have valuations $u$, $\ge u+1$ and $0$. The principal polygon is the single side from $(0,u)$ to $(2,0)$. Its residual polynomial is linear if $u$ is odd, and of the form $\lambda Y^2+\mu$ with $\lambda\mu\ne0$ if $u$ is even; in both cases it is separable since $\ell$ is odd. Every other irreducible factor of $\red F$ is simple and contributes no index. Formula \eqref{eq:ore} counts the lattice points at abscissa $1$, giving $\lfloor u/2\rfloor$. The formula for $v_\ell(d_K)$ follows from $\disc F=I_\alpha^2d_K$.
\end{proof}

There is also a description by trinomials. With $\beta=1+\alpha^2$ one has $\alpha=-p^k/\beta^m$ and
\[
\beta^{2m+1}-\beta^{2m}=p^{2k}.
\]
For $\ell\ne p$, $\beta$ is a unit in $\Z_\ell[\beta]$, so $\Z_\ell[\alpha]=\Z_\ell[\beta]$. The parity formula of Theorem~\ref{thm:indexaway} agrees with the discriminant theorem for trinomials of Llorente, Nart and Vila~\cite[Theorem~2]{LNV84}.

\begin{corollary}[Full index]\label{cor:fullindex}
Let $p\equiv3\pmod4$ and $\gcd(m,k)=1$, and let $D'$ be the largest divisor of $D$ prime to $p$. Then
\[
I_\alpha=p^{(m-1)(k-1)}\prod_{\ell\mid D'}\ell^{\lfloor v_\ell(D)/2\rfloor}.
\]
Consequently $\OK=\Z[\alpha]$ if and only if $(m-1)(k-1)=0$ and $D'$ is squarefree.
\end{corollary}

\begin{proof}
$F$ is irreducible by Corollary~\ref{cor:family}(a), and \eqref{eq:twoeval} holds for $\Phi=x^2+1$. Combine Theorem~\ref{thm:arith} with $d=2$ and Theorem~\ref{thm:indexaway}.
\end{proof}

For $p=19$ and $m=k=1$ one has $D=27\cdot19^2+4=7^2\cdot199$, so $I_\alpha=7$.

\begin{corollary}\label{cor:classes}
In the situation of Theorem~\ref{thm:arith}, the ideal classes of $\fP_0$ and $\fP_1$ have the same order, which divides $k$. Both are trivial if and only if some $\gamma\in\OK$ has $|\Nm_{K/\Q}(\gamma)|=p$.
\end{corollary}

\begin{proof}
By \eqref{eq:ideals} both classes are killed by $k$, and $p\OK=\fP_0\fP_1^m$ gives $[\fP_0]=[\fP_1]^{-m}$. Since $\gcd(m,k)=1$, $m$ is invertible modulo the order of $[\fP_1]$, so the two classes generate the same cyclic group and have the same order. The only ideal of absolute norm $p$ is $\fP_0$, because $\fP_1$ has norm $p^d$ with $d\ge2$. Thus the norm equation is solvable exactly when $\fP_0$ is principal.
\end{proof}

\begin{example}[Principal primes]\label{ex:principal}
Let $F=x^5+2x^3+x+27=x(x^2+1)^2+3^3$, so $p=3$, $m=2$, $k=3$. Here $\disc F=3^6\cdot7\cdot167\cdot1949$, and $D=7\cdot167\cdot1949$ is squarefree. Hence $I_\alpha=3^{(m-1)(k-1)}=9$, $d_K=20\,505\,429$, and \eqref{eq:basis} gives the global integral basis
\[
1,\quad\alpha,\quad\alpha^2,\quad u=\frac{\alpha^3+\alpha}{3},\quad\frac{\alpha^4+\alpha^2}{3}.
\]
Let $\gamma=3+2\alpha+\alpha^2+u=(\alpha^3+3\alpha^2+7\alpha+9)/3$. Its characteristic polynomial is
\[
3^{-5}\Res_x\bigl(F(x),\,3T-x^3-3x^2-7x-9\bigr)=T^5-11T^4+101T^3-40T^2+16T-3 ,
\]
so $\Nm_{K/\Q}(\gamma)=3$ and both primes above $3$ are principal.
\end{example}

\begin{proposition}\label{prop:splitA}
Let $A=\prod_{j=1}^r(x-a_j)$ with $a_j\in\Z$ pairwise distinct modulo $p$. Assume \eqref{eq:hyp} and that $F=A\Phi^m+p^k$ is irreducible. Then there are distinct primes $\fP_1,\dots,\fP_r,\fQ$ with
\[
p\OK=\fP_1\cdots\fP_r\,\fQ^m,\qquad(e,f)(\fP_j)=(1,1),\qquad(e,f)(\fQ)=(m,d),
\]
\[
(\alpha-a_j)=\fP_j^{\,k},\qquad(\Phi(\alpha))=\fQ^{\,k},\qquad v_p(I_\alpha)=\frac{d(m-1)(k-1)}2 .
\]
All these classes are killed by $k$, and $\prod_{j=1}^r[\fP_j]\cdot[\fQ]^m=1$.
\end{proposition}

\begin{proof}
For the lift $x-a_j$ we have $F(a_j)=p^k$ and $F'(a_j)=A'(a_j)\Phi(a_j)^m$, which is prime to $p$ because the $a_j$ are distinct modulo $p$ and $\red\Phi\nmid\red A$. So the $(x-a_j)$-polygon is one side of length one, with linear residual polynomial and no index contribution. In the $\Phi$-adic expansion $F=p^k+A\Phi^m$, the coefficient of $\Phi^m$ is $A\bmod\Phi$, which is nonzero modulo $(p,\Phi)$. The principal side runs from $(0,k)$ to $(m,0)$, with linear residual polynomial. Ore's theorem gives the factorization of $p$ and the index. Finally, $|\Nm_{K/\Q}(\alpha-a_j)|=|F(a_j)|=p^k$ and $|\Nm_{K/\Q}(\Phi(\alpha))|=|\Res(F,\Phi)|=p^{dk}$. Among the primes above $p$, the first element lies only in $\fP_j$ and the second only in $\fQ$. This determines the principal ideals, and the class relations follow from them and from $p\OK=\fP_1\cdots\fP_r\fQ^m$.
\end{proof}

\begin{example}[A prime class of order two]\label{ex:order2}
Take $p=3$, $m=1$, $k=2$, so $F=x^3+x+9$, and put $\theta=-\alpha$; then $\theta^3+\theta-9=0$. By Theorem~\ref{thm:arith} the prime $\fp$ of degree one above $3$ satisfies $(\theta)=\fp^2$. We show that $\fp$ is not principal.

Let $\varepsilon=2-\theta$. Its norm is $2^3+2-9=1$, and it is positive at the unique real embedding since $1<\theta<2$. Because $\theta\in\fp$, its residue at $\fp$ is $2\in\F_3$, a nonsquare. So $L=K(\sqrt\varepsilon)$ is a quadratic extension in which $\fp$ is inert. With $w=\theta+\theta^2$ one computes $w^2-\varepsilon=16+8\theta$. Hence $(w+\sqrt\varepsilon)/2$ is integral, being a root of $T^2-wT+(w^2-\varepsilon)/4$, whose discriminant is the unit $\varepsilon$. Therefore $L/K$ is unramified at every finite prime, and the real place stays real because $\varepsilon>0$ there. By Artin reciprocity for the ordinary class group~\cite{Mi20b}, the class $[\fp]$ maps to the Frobenius of $\fp$ in $\mathrm{Gal}(L/K)$, which is nontrivial. Since $[\fp]^2=1$, its order is exactly two. The other prime above $3$ represents the inverse class (Corollary~\ref{cor:classes}).
\end{example}

\section{A conjecture, computations and questions}\label{sec:questions}

\begin{conjecture}\label{conj}
For every prime $p\equiv3\pmod4$ and all $m,k\ge1$, the polynomial $x(x^2+1)^m+p^k$ is irreducible over $\Q$.
\end{conjecture}

By Corollary~\ref{cor:family}, a counterexample must have $g=\gcd(m,k)>1$ and $p^k\le2^m$, and must not have $g=2$ with $m\equiv2\pmod4$. Theorem~\ref{thm:reduction} restates the problem with coprime exponents, for $y\,\Phi(y)^e+p^h$ with $\Phi=y^{2g}+1$. However, for $g>1$ this $\Phi$ is reducible modulo $p$, so Corollary~\ref{cor:twoeval} does not apply: if $g$ is odd, $x^2+1$ divides $x^{2g}+1$; if $g$ is even, $x^{2g}+1$ is obtained by substituting $x^{g/2}$ into $X^4+1$, whose roots lie in $\F_{p^2}$ because $8\mid p^2-1$.

\subsection*{An individual case}
The triple $(p,m,k)=(3,4,2)$ lies outside all three ranges of Corollary~\ref{cor:family}, but has a short proof. Here $g=2$, $e=2$, $h=1$, and by Theorem~\ref{thm:reduction} it suffices to show that $y(y^4+1)^2+3$ is irreducible. Its reduction modulo $2$ is $H=X^9+X+1$. Repeated squaring modulo $H$ gives $X^{256}\equiv X^5+X$ and $X^{512}\equiv X$, so every irreducible factor of $H$ has degree dividing $9$. The Euclidean algorithm applied to $H$ and $X^8+X$ produces the remainders $X^2+X+1$ and $1$, so $\gcd(H,X^8+X)=1$ and $H$ has no factor of degree $1$ or $3$. Hence $H$ is irreducible over $\F_2$, and the monic polynomial $y(y^4+1)^2+3$ is irreducible over $\Q$.

\subsection*{Computations}
For a root $x$ of $x(x^{2g}+1)^e+p^h$, the substitutions
\[
Y=1+x^{2g},\qquad x=-\frac{p^h}{Y^e},\qquad Y^N-Y^{N-1}-p^{2gh}=0\quad(N=2ge+1)
\]
are mutually inverse and preserve the root field, so each case can equally be checked on a trinomial. Exact factorization over $\Q$ gives the following counts; in both rows $p$ runs over the primes $\equiv3\pmod4$ in the stated range.
\[
\begin{array}{llcc}
\toprule
\text{polynomial} & \text{range} & \text{tested} & \text{irreducible}\\
\midrule
x(x^2+1)^m+p^k & p\le23,\ 1\le m,k\le8,\ p^k<10^9 & 296 & 296\\[2pt]
y(y^{2g}+1)^e+p^h & p\le19,\ g\ge2,\ \gcd(e,h)=1,\ p^h\le2^e,\ 2ge+1\le90 & 499 & 499\\
\bottomrule
\end{array}
\]
The first row includes all pairs $(m,k)$, coprime or not. By Theorem~\ref{thm:reduction}, the second row covers $x(x^2+1)^{ge}+p^{gh}$, and the condition $p^h\le2^e$ is the condition $p^k\le2^m$ of Corollary~\ref{cor:family}(b). For the second row it suffices to range over $2\le g\le44$, $1\le e\le\lfloor44/g\rfloor$ and $1\le h\le e$, keeping the displayed inequalities. The general statement remains conjectural.

\subsection*{Questions}
\begin{enumerate}[label=(\arabic*)]
\item Can the finite lists of Corollary~\ref{cor:fixedA} be turned into a classification for cubic and quartic $A$, as Corollary~\ref{cor:quadA} does for quadratic $A$?
\item What is the corresponding classification when $\Phi$ is a monic quadratic defining an imaginary quadratic order (which, like $\Zi$, has finitely many units)?
\item Examples~\ref{ex:principal} and~\ref{ex:order2} show that the distinguished primes can be principal or not. When are several of the classes in Proposition~\ref{prop:splitA} independent?
\end{enumerate}
For question (3), let $k=\ell$ be prime and let $V$ be the subgroup of $K^\times/K^{\times\ell}$ generated by the classes of the elements $\alpha-a_j$. Each element of $V$ generates the $\ell$th power of an ideal; sending it to the class of that ideal's $\ell$th root defines a homomorphism $V\to\Cl(K)[\ell]$, whose kernel is contained in the image of $\OK^\times/\OK^{\times\ell}$. This gives the unit-corrected lower bound
\[
\dim_{\F_\ell}\Cl(K)[\ell]\ \ge\ \dim_{\F_\ell}V-\dim_{\F_\ell}\bigl(\OK^\times/\OK^{\times\ell}\bigr),
\]
in the spirit of the class-number divisibility method of~\cite{AI84}.

\section*{Acknowledgements}

I want to gracefully extend my thanks to Professor Aprameyo Pal at Harish-chandra Research Institute, for his immense guidance, constant encouragement, and teaching me the related concepts required to develop this work. Claude was used in revising the exposition.

\appendix
\section{Proof of Theorem~\ref{thm:family2}}\label{app:A}

Throughout, $ab\ne0$, $a\ne-1$, $\gcd(a,b)=1$ and $L=a^2+b^2$, and
\[
F_3=2bx^5-2ax^4+2bx^3+x^2+bx+(a+1),\qquad F_4=F_3-2ax^6 .
\]
Both are primitive with constant term $a+1\ne0$, and $F_3(i)=-a+bi$, $F_4(i)=a+bi$ are Gaussian primes. In any factorization exactly one factor takes a unit value at $i$. A factor with unit value may be multiplied by $-1$, so in \eqref{eq:unit} we may take $\rho\in\{1,x\}$. For $F_3$ (degree $5$) we must exclude linear factors and a quadratic--cubic split with either factor unit-valued. For $F_4$ (degree $6$) we must exclude linear factors, a quadratic--quartic split with either factor unit-valued, and a cubic--cubic split.

\subsection*{Linear factors}
A primitive linear factor $ux+v$ has $u\ne0$ and $v\ne0$, so its value $v+ui$ is not a unit and is an associate of $F_j(i)$. The four associates give two possible roots for each polynomial, and
\[
\begin{aligned}
b^2F_3(a/b)&=(2a+1)L, & a^5F_3(-b/a)&=L\bigl(a^3(a+1)-2b^2L\bigr),\\
a^2F_4(b/a)&=(a+1)L, & b^6F_4(-a/b)&=-L\bigl(2a^3L-b^4\bigr).
\end{aligned}
\]
The values on the left are nonzero. If $F_3(-b/a)=0$, then $a^3(a+1)=2b^2a^2+2b^4$, so $a^2\mid2b^4$ and hence $a=1$ (as $a\ne-1$); this leads to $b^2(1+b^2)=1$, which is impossible. If $F_4(-a/b)=0$, then $a^3\mid b^4$, again forcing $a=1$ and then $(b^2-1)^2=3$, which is impossible. So neither polynomial has a linear factor.

\subsection*{Quadratic factors with unit value}
Such a factor is $G=n(x^2+1)+\rho$ with $n\ne0$.

\emph{Case $\rho=1$.} Modulo $G$ we have $x^2\equiv z:=-(n+1)/n$. For both $F_3$ and $F_4$, the coefficient of $x$ in the remainder is $b(1+2z+2z^2)$, which is nonzero because $1+2z+2z^2=2(z+\tfrac12)^2+\tfrac12>0$.

\emph{Case $\rho=x$.} Reduce using $x^2\equiv-x/n-1$ and set both coefficients of the remainder equal to zero. Solving for $a$ and $b$ gives
\[
\begin{array}{lcc}
\toprule
 & a & b\\
\midrule
F_3 & -\dfrac{2(n^2-1)}{n^4+2n^2-2} & \dfrac{n(n^2-2)}{n^4+2n^2-2}\\[10pt]
F_4 & \dfrac{2(n^2-1)}{(n^2-2)^2} & \dfrac{n^4-4n^2+2}{n(n^2-2)^2}\\
\bottomrule
\end{array}
\]
All denominators are nonzero for nonzero integers $n$. For $|n|=1$ both rows give $a=0$. For $|n|\ge2$ the first row gives $0<|a|<1$. The second row gives $a=3/2$ for $|n|=2$ and $0<a<1$ for $|n|\ge3$. In no case is $a$ a nonzero integer.

\subsection*{Cubic factors with unit value}
Such a factor is $G=(x^2+1)(nx+c)+\rho$ with $n\ne0$. For $F\in\{F_3,F_4\}$ let $R_G(F)$ be the pseudo-remainder of $F$ by $G$, that is, the remainder multiplied by $\lc(G)^{\deg F-\deg G+1}$. It is computed without divisions: starting from $P=F$, perform for $j=\deg F,\dots,\deg G$, in that order,
\begin{equation}\label{eq:prem}
P\longleftarrow\lc(G)\,P-\bigl([x^j]P\bigr)\,x^{j-\deg G}G .
\end{equation}
The three coefficients of $R_G(F)$ are linear forms in $a,b,1$. Let $\mathcal M$ be the $3\times3$ matrix whose rows are these coefficients (in ascending powers of $x$) and whose columns correspond to $a,b,1$. A cubic divisor requires $\mathcal M(a,b,1)^{\mathsf T}=0$, and in particular $\det\mathcal M=0$.

\emph{The quintic $F_3$.} Suppressing nonzero powers of $n$ in the determinant, we find:
\[
\begin{array}{lll}
\toprule
\rho & \det\mathcal M=0 & \text{consequence of the first two rows}\\
\midrule
1 & 4c+n^2+4=0 & a=\dfrac{t^2-1}{t^4+1},\ \ b=-\dfrac{2t}{t^4+1}\quad(n=2t,\ c=-(t^2+1))\\[10pt]
x & 2c^2=(n+2)(n^2+2n+2) & a=-\dfrac{2}{(n+2)^2+2}\\
\bottomrule
\end{array}
\]
For $\rho=1$ the cross product of the first two rows is proportional to $\bigl(-(2c+n^2),\,2n,\,-(2c^2-n^2)\bigr)$, and substituting $n=2t$, $c=-(t^2+1)$ gives the stated values. Here $t\ne0$, and $a$ is either $0$ or strictly between $0$ and $1$. For $\rho=x$, eliminating with the determinant equation gives $\bigl((n+2)^2+2\bigr)a=-2$, whose only integer solution is $a=-1$, which is excluded. This completes the quadratic--cubic case and proves that $F_3$ is irreducible.

\emph{The sextic $F_4$, $\rho=x$.} The determinant equation is
\[
4c^2(n+1)=(n^2+2n+2)^2=\bigl((n+1)^2+1\bigr)^2 .
\]
Since $n+1$ is coprime to $(n+1)^2+1$, this forces $n+1=\pm1$. The value $n=0$ is excluded, and $n=-2$ gives $-4c^2=4$, which is impossible.

\emph{The sextic $F_4$, $\rho=1$.} Put $N=n^2$ and $M=c^2+2c+2=(c+1)^2+1>0$. The determinant equation and the vanishing of $\mathcal M(a,b,1)^{\mathsf T}$ (via the cross product of the last two rows) give, respectively,
\[
E_1:=N^2+(4c+2)N-2cM=0,\qquad E_2:=a\bigl(c^2M+2(c+1)N\bigr)-cM+(c+1)N=0 .
\]
For $E_2$: the first and last coordinates of that cross product are proportional to $N(2c+N)$ and $2\{c^2M+2(c+1)N\}$, and $E_1$ is used to eliminate $N^2$; no division by either coordinate is needed. The resultant of $E_1$ and $E_2$ with respect to $N$ is
\[
c(c+2)M\Bigl\{a^2(c^4-6c^2-8c-4)-a(2c^3+4c^2+2c+2)+c^2+2c\Bigr\}.
\]
Suppose first $|c|\ge5$, and put $v=|c|$. Then
\[
c^4-6c^2-8c-4-|2c^3+4c^2+2c+2|-|c^2+2c|\ \ge\ v^4-2v^3-11v^2-12v-6>0 .
\]
Since $|a|\ge1$, the term $a^2(c^4-6c^2-8c-4)$ then exceeds the other two terms in absolute value, so the braces cannot vanish; also $c(c+2)M\ne0$. Hence $|c|\le4$. For these nine values of $c$, the integer roots $N$ of $E_1$ occur only for $c=-2$ (roots $2,4$), $c=0$ (roots $-2,0$) and $c=4$ (roots $-26,8$). The only positive perfect square among them is $N=4$, with $c=-2$, so $n=\pm2$. For $c=-2$ and $n=\pm2$, the constant coefficient and the $x^2$-coefficient of $R_G(F_4)$ differ by $8a$; both must vanish, so $a=0$, which is excluded. This rules out cubic factors with unit value, hence the cubic--cubic split.

\subsection*{Quadratic factors with nonunit value in the sextic}
It remains to exclude a quadratic factor $H$ of $F_4$ whose quartic cofactor takes the unit value. Write $H=s(x^2+1)+vx+u$ with $s\ne0$. Then $H(i)=u+vi$ is an associate of $a+bi$; replacing $H$ by $-H$ if necessary, $(u,v)$ is $(a,b)$ or $(-b,a)$. Let $r_0+r_1x=R_H(F_4)$, computed by \eqref{eq:prem}. Divisibility requires $r_0$ and $r_1$, as polynomials in $s$, to have a common root, so $\Res_s(r_0,r_1)=0$.

\emph{Case $(u,v)=(a,b)$.} The resultant equals
\[
-64a^5b^{13}(a+1)L^5\Bigl\{4a(3a+2)L^2-b^4(b^2-1-2a)\Bigr\}.
\]
If the braces vanish, then $L^2\mid b^4(b^2-1-2a)$, and since $\gcd(L,b)=1$ we get $L^2\mid b^2-1-2a$. For $L\ge3$ we have $|b^2-1-2a|\le L+2<L^2$; for $L=2$ the only allowed case is $a=1$, $b^2=1$, where $|b^2-1-2a|=2<4$. Hence $b^2=1+2a$, and the braces reduce to $4a(3a+2)L^2\ne0$, a contradiction.

\emph{Case $(u,v)=(-b,a)$.} The resultant equals $32a^{15}L^5P(a,b^2)$, where
\[
\begin{aligned}
P(a,B)={}&a^{10}-4a^9+2a^8+4a^7+a^6\\
&-(40a^8+54a^7+16a^6-10a^5)B-(112a^6+126a^5+36a^4-8a^3)B^2\\
&-(92a^4+96a^3+28a^2)B^3-(20a^2+16a+4)B^4 .
\end{aligned}
\]
Modulo $a$ this is $-4B^4=-4b^8$, so $a\mid4$ because $\gcd(a,b)=1$. Since $a\ne-1$, it remains to test $a\in\{1,\pm2,\pm4\}$. The squares modulo $9$ are $0,1,4,7$, and the values of $P(a,B)$ modulo $9$ are
\[
\begin{array}{c|cccc}
a\backslash B\bmod9 & 0 & 1 & 4 & 7\\
\hline
1,\ -2,\ 4 & 4 & 3 & 3 & 3\\
2 & 1 & 5 & 8 & 2\\
-4 & 7 & 8 & 2 & 5
\end{array}
\]
None vanishes. This exhausts all possible factorizations of $F_4$ and completes the proof of Theorem~\ref{thm:family2}.


\begin{thebibliography}{99}
\bibitem{AI84} T.~Azuhata and H.~Ichimura, On the divisibility problem of the class numbers of algebraic number fields, \emph{J. Fac. Sci. Univ. Tokyo Sect. IA Math.} \textbf{30} (1984), no.~3, 579--585.
\bibitem{BBBC22} A.~I.~Bonciocat, N.~C.~Bonciocat, Y.~Bugeaud and M.~Cipu, Apollonius circles and irreducibility criteria for polynomials, \emph{Indag. Math. (N.S.)} \textbf{33} (2022), 421--439. arXiv:2103.15479.
\bibitem{BBZ11} A.~I.~Bonciocat, N.~C.~Bonciocat and A.~Zaharescu, On the irreducibility of polynomials that take a prime power value, \emph{Bull. Math. Soc. Sci. Math. Roumanie (N.S.)} \textbf{54(102)} (2011), 41--54.
\bibitem{Bo15} N.~C.~Bonciocat, Schönemann--Eisenstein--Dumas-type irreducibility conditions that use arbitrarily many prime numbers, \emph{Comm. Algebra} \textbf{43} (2015), 3102--3122. arXiv:1304.0874.
\bibitem{Bo25} N.~C.~Bonciocat, Irreducibility criteria for pairs of polynomials whose resultant is a prime number, 2025. arXiv:2311.18568v2.
\bibitem{Du06} G.~Dumas, Sur quelques cas d'irréductibilité des polynômes à coefficients rationnels, \emph{J. Math. Pures Appl. (6)} \textbf{2} (1906), 191--258.
\bibitem{EMN12} L.~El~Fadil, J.~Montes and E.~Nart, Newton polygons and $p$-integral bases of quartic number fields, \emph{J. Algebra Appl.} \textbf{11} (2012), 1250073. Theorem numbering as in arXiv:0906.2629v1.
\bibitem{Gu13} N.~H.~Guersenzvaig, Simple arithmetical criteria for irreducibility of polynomials with integer coefficients, \emph{Integers} \textbf{13} (2013), A1.
\bibitem{Ja20} A.~Jakhar, On the irreducible factors of a polynomial, \emph{Proc. Amer. Math. Soc.} \textbf{148} (2020), 1429--1437.
\bibitem{JS20} A.~Jakhar and K.~Srinivas, On the irreducible factors of a polynomial II, \emph{J. Algebra} \textbf{556} (2020), 649--655.
\bibitem{JK17} B.~Jhorar and S.~K.~Khanduja, A generalization of the Eisenstein--Dumas--Schönemann irreducibility criterion, \emph{Proc. Edinb. Math. Soc. (2)} \textbf{60} (2017), 937--945.
\bibitem{KK11} S.~K.~Khanduja and R.~Khassa, A generalization of Eisenstein--Schönemann irreducibility criterion, \emph{Manuscripta Math.} \textbf{134} (2011), 215--224.
\bibitem{LNV84} P.~Llorente, E.~Nart and N.~Vila, Discriminants of number fields defined by trinomials, \emph{Acta Arith.} \textbf{43} (1984), 367--373.
\bibitem{Mi20a} J.~S.~Milne, \emph{Algebraic Number Theory}, v3.08 (2020). \url{https://www.jmilne.org/math/CourseNotes/ANT.pdf}.
\bibitem{Mi20b} J.~S.~Milne, \emph{Class Field Theory}, v4.03 (2020). \url{https://www.jmilne.org/math/CourseNotes/CFT.pdf}.
\bibitem{SK19} J.~Singh and S.~Kumar, A new class of irreducible polynomials, 2019. arXiv:1908.05587.
\bibitem{SRL17} P.~Singthongla, N.~Rompurk Kanasri and V.~Laohakosol, Prime elements and irreducible polynomials over some imaginary quadratic fields, \emph{Kyungpook Math. J.} \textbf{57} (2017), 581--600.
\bibitem{Th07} R.~Thangadurai, Irreducibility of polynomials whose coefficients are integers, \emph{Math. Newsletter} \textbf{17} (2007), no.~2, 29--37.
\bibitem{TY16} R.~Thiemann and A.~Yamada, Polynomial factorization, \emph{Archive of Formal Proofs} (2016), \S9. \url{https://isa-afp.org/entries/Polynomial_Factorization.html}.
\bibitem{We13} S.~H.~Weintraub, A mild generalization of Eisenstein's criterion, \emph{Proc. Amer. Math. Soc.} \textbf{141} (2013), 1159--1160.
\end{thebibliography}
\end{document}